\documentclass[12pt]{article}
\usepackage[top=0.92in,bottom=0.92in,left=1in,right=1in]{geometry}
\usepackage[T1]{fontenc}
\usepackage{lmodern,microtype}
\usepackage{amsmath,amsthm,amssymb,mathtools}
\usepackage{enumitem,array,booktabs,longtable}
\usepackage{needspace}
\setlist[enumerate]{topsep=3pt,itemsep=2pt,parsep=0pt,partopsep=0pt}
\usepackage{hyperref}
\hypersetup{colorlinks=true,linkcolor=blue,citecolor=blue,urlcolor=blue,
 pdftitle={Binomial Rays Modulo 3 and 5, and Shifted Vanishing under a Primitive-Root Hypothesis},
 pdfauthor={Hongjian Li, Weilin Zhang, Pingzhi Yuan}}
\allowdisplaybreaks
\numberwithin{equation}{section}
\newtheorem{theorem}{Theorem}[section]
\newtheorem{lemma}[theorem]{Lemma}
\newtheorem{proposition}[theorem]{Proposition}
\newtheorem{corollary}[theorem]{Corollary}
\theoremstyle{definition}
\newtheorem{definition}[theorem]{Definition}
\newtheorem{problem}[theorem]{Problem}
\theoremstyle{remark}
\newtheorem{remark}[theorem]{Remark}
\newcommand{\F}{\mathbb F}
\begin{document}
\title{Binomial Rays Modulo \(3\) and \(5\), and Shifted Vanishing under a Primitive-Root Hypothesis}
\author{
Hongjian Li$^{1,}$\footnote{E-mail: lhj@gdufs.edu.cn. Supported by the Youth Fund Project for Humanities and Social Sciences Research of the Ministry of Education of China, entitled "Research on the Decidability of Matrix Diophantine Equations to Expand the Pool of Candidate Hard Problems for Post-Quantum Cryptography" (Grant No. 26YJCAQ005), and by the Projects of Guangdong University of Foreign Studies (Grant Nos. 2026XJJG050 and 2024RC063).}\quad
Pingzhi Yuan$^{2,}$\footnote{E-mail: yuanpz@scnu.edu.cn. Supported by the National Natural Science Foundation of China (Grant No. 12571003) and the Basic and Applied Basic Research Foundation of Guangdong Province (Grant No. 2024A1515010589).}\quad
Weilin Zhang$^{3,}$\footnote{Corresponding author. E-mail: weilin@gzhu.edu.cn.}\\
{\small\it $^{1}$School of Mathematics and Statistics, Guangdong University of Foreign Studies,}\\
{\small\it Guangzhou 510006, Guangdong, P. R. China}\\
{\small\it $^{2}$School of Mathematical Sciences, South China Normal University,}\\
{\small\it Guangzhou 510631, Guangdong, P. R. China}\\
{\small\it $^{3}$School of Mathematics and Information Science, Guangzhou University,}\\
{\small\it Guangzhou 510006, Guangdong, P. R. China}
}
\date{}
\maketitle

\noindent\textbf{Abstract.}\quad
For integers $0<D<C$, let $A_n(C,D)=\binom{Cn}{Dn}$. A sequence is
$p$-solvable if each residue modulo $p$ occurs infinitely often.
Moshe classified $p$-solvability for primes $p>5$ and left the complete
classification for $p=3,5$ open. We prove that for $p\in\{3,5\}$ the
sequence $(A_n(C,D))_{n\ge0}$ is $p$-solvable exactly when
$\nu_p(C)\le\nu_p(D)$ and $(C,D)\notin\{(4m,2m):m\in\mathbb Z_{\ge1}\}$,
where $\nu_p$ denotes the $p$-adic valuation. Together with the known
cases, this gives a classification for every prime. For distinct primes
$a,p$, integers $0<b<a$ and $c,d\in\mathbb Z$, assume that $p$ is a
primitive root modulo $a$. Then $\binom{an+c}{bn+d}$ vanishes modulo $p$
at every proper index $n\ge0$ (where $0\le bn+d\le an+c$) exactly when
\[
 ad=b(c+1),\quad p\mid a-b,
 \qquad\text{or}\qquad
 a(d+1)=b(c+1),\quad p\mid b.
\]
In all other cases every residue modulo $p$ occurs infinitely often at
proper indices. We also give additional vanishing families for which
$p$ is not a primitive root modulo $a$ and a finite test for eventual
vanishing whenever $p\nmid a$.



\section{Introduction}\label{sec:intro}

Let $p$ be a prime, and let $\nu_p$ denote the $p$-adic valuation.
Following Moshe \cite{Moshe2007}, an integer sequence
$(a_n)_{n\ge0}$ is called \emph{$p$-solvable} if every residue class modulo
$p$ occurs infinitely often. For the binomial ray
\(A_n(C,D)=\binom{Cn}{Dn},\quad 0<D<C\),
Moshe proved \cite[Theorem~1]{Moshe2007}, for every prime $p>5$, that
\((A_n(C,D))_{n\ge0}\text{ is $p$-solvable} \iff \nu_p(C)\le\nu_p(D)\).
For $p=3,5$, he observed that a central ray, where $C=2D$, has
only square nonzero values when $D$ is even. He posed the complete
classification for these two primes as Open Question~4
\cite[Open Question~4]{Moshe2007}. His proof already covers the normalized
$p=5$ cases with $D\not\equiv0,C/2,C\pmod5$. It also treats special cases
for $p=3$, including $D=1$ \cite[Section~3.3]{Moshe2007}.
For classical background on binomial coefficients modulo primes and related
automatic structures, see Fine~\cite{Fine1947} and
Allouche--Shallit~\cite{AlloucheShallit2003}.

Throughout the paper, ordinary binomial coefficients are used with
nonnegative upper and lower arguments, with the standard convention
$\binom NK=0$ when $K>N$.
The first main theorem answers Moshe's question.

\begin{theorem}\label{thm:main}
Let $p\in\{3,5\}$ and let $C,D$ be integers with $0<D<C$. Then
\[
\left(\binom{Cn}{Dn}\right)_{n\ge0}\text{ is $p$-solvable}
\iff{} \nu_p(C)\le\nu_p(D)
\text{\ and\ }(C,D)\notin\{(4m,2m):m\in\mathbb Z_{\ge1}\}.
\]
\end{theorem}

Combining Theorem~\ref{thm:main}, Moshe's theorem, and the elementary
case $p=2$ gives a classification for every prime. The proof of the
following corollary is given at the end of Section~\ref{sec:p5}.

\begin{corollary}\label{cor:all-primes}
Let $p$ be any prime and let $C,D$ be integers with $0<D<C$. Then
\(\left(\binom{Cn}{Dn}\right)_{n\ge0}\text{ is $p$-solvable}\)
if and only if
\[
\begin{cases}
 \nu_p(C)\le\nu_p(D),& p=2\text{ or }p>5,\\[1mm]
 \nu_p(C)\le\nu_p(D)\text{ and }(C,D)\notin\{(4m,2m):m\in\mathbb Z_{\ge1}\},
   & p=3\text{ or }5.
\end{cases}
\]
\end{corollary}

For $p=3,5$, it suffices to find one nonsquare value. After the central
rays are separated, we use a scale-free Lucas graph to construct such a
value from a signed walk. In the first floor band and in the near-central
quinary case, two walks with the same endpoints have opposite signs.
A return to a power of $p$ then produces an odd closed walk.

We now pass from unshifted rays to families with integer shifts.  The
same Lucas block-separation mechanism links their value sets, as made
precise by Proposition~\ref{shift:prop:action} and
Corollary~\ref{shift:cor:p35-full-action}.  For fixed integers $a>b>0$ and shifts $c,d\in\mathbb Z$, we restrict
attention to the cofinite set of \emph{proper indices}
\begin{equation}\label{eq:proper-index-set}
 \mathcal I(a,b;c,d)
 :=\{n\in\mathbb Z_{\ge0}:0\le bn+d\le an+c\}.
\end{equation}
This removes only finitely many small indices and therefore does not affect
eventual or infinite-occurrence statements.

The shifted problem also fits into an existing line of work on modular
distribution.  Guo and Krattenthaler conjectured that, whenever $0<b<a$ and $p\nmid a$, for every
choice of integer shifts $\alpha,\beta$ each residue modulo $p$ occurs
infinitely often among
\(\binom{an+\alpha}{bn+\beta} \quad (n\ge1)\)
\cite[Conjecture~7.1]{GuoKrattenthaler2014}.  In the special case of zero
upper shift, their Theorem~2.2 shows that, for every fixed integer $\beta$
and $p\nmid a$, the congruence
$\binom{an}{bn+\beta}\equiv\pm1\pmod p$ holds for infinitely many positive
integers $n$ \cite[Theorem~2.2]{GuoKrattenthaler2014}.  The unshifted specialization
$\alpha=\beta=0$ already contains the counterexample
$(a,b,p)=(4,2,3)$, and also $(4,2,5)$, by Moshe's 2007 observation above.
Vsemirnov later exhibited additional counterexamples to this conjecture for $p=5$
\cite{Vsemirnov2014}.  Yaqubi and Mirzavaziri subsequently obtained partial
positive results toward the shifted distribution conjecture under additional
hypotheses \cite[Theorem~4.2]{YaqubiMirzavaziri2018}.  He and Yuan summarize this line of
work and formulate the weaker nonvanishing question asking whether at least
one $n$ must satisfy
\(\binom{an+\alpha}{bn+\beta}\not\equiv0\pmod p\)
\cite[Problem~3.5]{HeYuan2024}. They proved nonvanishing for arbitrary
integer shifts when $p>a>b>0$, without a primitive-root hypothesis
\cite[Theorem~1.6]{HeYuan2024}.

A multiplicative lemma of He and Yuan explains why this weaker question is
natural.  On the proper-index set \eqref{eq:proper-index-set}, put
\[
 \mathcal A_p(a,b;c,d)
 =\left\{\binom{an+c}{bn+d}\bmod p:
 n\in\mathcal I(a,b;c,d)\right\}.
\]
A block form of Lucas' theorem gives
\[
 \mathcal A_p(a,b;0,0)\,\mathcal A_p(a,b;c,d)
 \subseteq \mathcal A_p(a,b;c,d),
\]
which is the mechanism behind \cite[Lemma~3.1]{HeYuan2024}.
For $p\nmid a$, Proposition~\ref{shift:prop:action} shows that each
shifted value attained at a proper index recurs arbitrarily far out and
that $0$ occurs infinitely often. He and Yuan had shown that $0$ is
attained \cite[Proposition~3.3]{HeYuan2024}. If
the unshifted nonzero values form $\F_p^\times$, a single nonzero shifted value then implies
that every residue occurs infinitely often.

We therefore study the opposite extreme and classify the shifted families
that eventually vanish modulo $p$.  For the shifted classification we assume
\begin{equation}\label{eq:standing}
 a,p\text{ are distinct primes},\qquad b\in\mathbb Z,\quad 0<b<a,
 \qquad p\text{ is a primitive root modulo }a.
\end{equation}
Here and below, this means that the multiplicative order of $p$ modulo $a$
is $a-1$.
For arbitrary $c,d\in\mathbb Z$, we ask when
\(p\mid\binom{an+c}{bn+d}\) for all sufficiently large $n$.

\Needspace{7\baselineskip}
\begin{theorem}
\label{thm:main-classification}
Assume \eqref{eq:standing}, and let $c,d\in\mathbb Z$.  The following are
equivalent:
\begin{enumerate}[label=\textup{(\alph*)}]
 \item The divisibility $p\mid\binom{an+c}{bn+d}$ holds for all sufficiently large $n$.
 \item The divisibility $p\mid\binom{an+c}{bn+d}$ holds for every
 $n\in\mathcal I(a,b;c,d)$.
 \item Exactly one of the following two alternatives holds:
 \begin{enumerate}[label=\textup{(\roman*)}]
  \item The conditions $ad=b(c+1)$ and $p\mid a-b$ hold.
  \item The conditions $a(d+1)=b(c+1)$ and $p\mid b$ hold.
 \end{enumerate}
\end{enumerate}
\end{theorem}

Both vanishing branches require $p<a$, since $p$ divides either $b$ or
$a-b$. For shifts outside these branches under \eqref{eq:standing},
Corollary~\ref{shift:cor:distribution-dichotomy} gives infinitely many
occurrences of every residue. The primitive-root hypothesis is used to
force $a\mid c+1$ in the necessity proof. After translation to upper
shift $-1$, the rigidity argument applies whenever $p\nmid a$.
Sufficiency follows from the following result, proved in
Section~\ref{sec:shifted}.

\begin{theorem}\label{thm:sufficient}
Let $p$ be a prime and let $a>b>0$ be integers with $p\nmid a$.
\begin{enumerate}[label=\textup{(\roman*)}]
 \item If $a\equiv b\pmod p$, then
 \(p\mid\binom{an-1}{bn}\quad(n\ge1)\).
 \item If $p\mid b$, then
 \(p\mid\binom{an-1}{bn-1}\quad(n\ge1)\).
\end{enumerate}
\end{theorem}

The paper is organized as follows. Section~\ref{sec:common} gives the common reduction, the graph realization, and the shared Lucas tools. Sections~\ref{sec:p3} and~\ref{sec:p5} give the finite paths for the two exceptional primes.  Section~\ref{sec:shifted} proves Theorems~\ref{thm:main-classification} and~\ref{thm:sufficient}, using block separation and a digit test for the normalized lower offset.  Section~\ref{sec:conclusion} records consequences and counterexamples, and formulates open problems beyond the primitive-root hypothesis.

\section{Preliminaries}\label{sec:common}
We begin with the Lucas criterion, block separation and the reduction to a
nonsquare witness, then introduce the graph and the local tools used
in the two prime-specific proofs.

For nonnegative integers $K,N$, write $K\preceq_p N$ when each base-$p$
digit of $K$ is at most the corresponding digit of $N$.  Lucas' theorem
\cite[p.~52]{Lucas1878} gives
\begin{equation*}
 \binom NK\not\equiv0\pmod p\quad\Longleftrightarrow\quad K\preceq_p N.
\end{equation*}
For $0\le K\le N$, this is equivalent to the addition $K+(N-K)$
being carry-free.  This criterion is also the
zero-valuation case of Kummer's theorem \cite{Kummer1852}.
If $Q=p^s$ and
\(N=N_1Q+N_0,\quad K=K_1Q+K_0,\quad 0\le N_0,K_0<Q\),
then separation of the lower $s$ digits gives
\begin{equation}\label{eq:block-lucas}
 \binom NK\equiv\binom{N_1}{K_1}\binom{N_0}{K_0}\pmod p.
\end{equation}
For $0<D<C$, put
\[
G_p(C,D)=
\left\{\binom{Cn}{Dn}\bmod p:n\ge1\right\}\setminus\{0\}.
\]
The following facts are due to Moshe \cite[Lemmas~10--11]{Moshe2007}.
We include the argument for use in both classifications.

\begin{proposition}
\label{prop:value-group}
Let $p$ be a prime and let $C,D$ be integers with $0<D<C$.
\begin{enumerate}[label=\textup{(\roman*)}]
\item
$G_p(C,D)$ is either empty or a subgroup of $\F_p^\times$.

\item
$G_p(C,D)=\varnothing$ if and only if $\nu_p(C)>\nu_p(D)$.

\item
For every $r\in G_p(C,D)\cup\{0\}$, there exist infinitely many positive integers $n$ such that
\[
\binom{Cn}{Dn}\equiv r\pmod p.
\]
In particular, if $G_p(C,D)=\F_p^\times$, then $\left(\binom{Cn}{Dn}\right)_{n\ge0}$ is $p$-solvable.

\item
If $\alpha=\nu_p(C)\le\nu_p(D)$, then, for every $n\ge0$,
\begin{equation}\label{eq:valuation-reduction}
\binom{Cn}{Dn}\equiv
\binom{(C/p^\alpha)n}{(D/p^\alpha)n}\pmod p.
\end{equation}
\end{enumerate}
\end{proposition}

\begin{proof}
For positive integers $u,v$, choose $s$ with $Cv<p^s$, which also
implies $Dv<p^s$. For $n=up^s+v$, the upper and lower arguments are
$Cu p^s+Cv$ and $Du p^s+Dv$, respectively. Their lower $s$ digits
are therefore precisely the digits of $Cv$ and $Dv$. By
\eqref{eq:block-lucas},
$\binom{Cn}{Dn}\equiv\binom{Cu}{Du}\binom{Cv}{Dv}\pmod p$.
Thus any nonempty $G_p(C,D)$ is a multiplicatively closed subset of the
finite group $\F_p^\times$ and hence a subgroup: positive powers of any
member give the identity and its inverse. If $\nu_p(C)>\nu_p(D)$, then for $n\ge1$ one has
$\nu_p(Cn)>\nu_p(Dn)$. At position $\nu_p(Dn)$, the digit of $Cn$ is
zero while that of $Dn$ is nonzero. Lucas' theorem consequently gives
zero. If $\alpha=\nu_p(C)\le\nu_p(D)$, both arguments $Cn,Dn$ are
divisible by $p^\alpha$. Their last $\alpha$ base-$p$ digits are
zero, and deleting these common trailing digits leaves every Lucas
factor unchanged, proving \eqref{eq:valuation-reduction}. Write $C_0=C/p^\alpha$ and
$D_0=D/p^\alpha$. Choose $e\ge1$ with $p^e\equiv1\pmod{C_0}$, using
$p\nmid C_0$. Then $n=(p^e-1)/C_0$ is positive, and all $e$ digits of
$C_0n$ are $p-1$. Every base-$p$ digit of $D_0n$, which lies between $0$ and
$p^e-1=C_0n$, is therefore at most the corresponding upper digit $p-1$.
Lucas' theorem gives a nonzero value.

To obtain a zero, take $Q=p^e>C$ and $n=Q-1$. The low $e$ digits of
$Dn$ and $(C-D)n$ represent $Q-D$ and $Q-(C-D)$, respectively.
Their sum is $2Q-C$, which lies strictly between $Q$ and $2Q$
because $0<C<Q$. Thus addition of the lower $e$-digit blocks produces
a carry into position $e$, so Kummer's theorem gives
$\binom{Cn}{Dn}\equiv0\pmod p$.
Finally, replacing any positive witness $n$ by $p^j n$ preserves its
residue by Lucas' theorem and gives infinitely many positive witnesses.
\end{proof}

For odd $p$, let $\chi_p:\F_p^\times\to\{1,-1\}$ denote the quadratic character.

\begin{proposition}\label{prop:one-nonsquare}
Let $p\in\{3,5\}$ and let $0<D<C$ be integers. Then $\left(\binom{Cn}{Dn}\right)_{n\ge0}$ is $p$-solvable if and only if it contains a quadratic nonresidue modulo $p$.
\end{proposition}
\begin{proof}
For $p\in\{3,5\}$, every quadratic nonresidue generates
$\F_p^\times$. If the sequence contains such a residue at a positive
index, Proposition~\ref{prop:value-group} therefore gives
$G_p(C,D)=\F_p^\times$ and shows that every residue occurs infinitely
often. A nonsquare cannot occur only at $n=0$, since
$\binom00=1$. Conversely, $p$-solvability entails the occurrence of
a quadratic nonresidue.
\end{proof}

\begin{proposition}\label{prop:central-common}
Let $p\in\{3,5\}$ and let $D$ be a positive integer. Then $\left(\binom{2Dn}{Dn}\right)_{n\ge0}$
is $p$-solvable if and only if $D$ is odd.
\end{proposition}

\begin{proof}
For $m=Dn$, a nonzero value of $\binom{2m}{m}$ modulo $p$ is
equivalent, by the carry criterion, to doubling $m$ without a carry.
Hence every base-$p$ digit $a_i$ of $m$ satisfies
$0\le a_i\le(p-1)/2$, and the corresponding digit of $2m$ is
$2a_i$. For these digits,
$\chi_p\binom{2a_i}{a_i}=(-1)^{a_i}$: for $p=3$ the factors are
$1,2$, and for $p=5$ they are $1,2,\binom42\equiv1\pmod5$.
Lucas' theorem and $p\equiv1\pmod2$ give
$\chi_p\binom{2m}{m}=(-1)^{\sum_i a_i}=(-1)^m$.
If $D$ is even, every nonzero value is therefore a square,
so the sequence cannot be $p$-solvable.

If $D=p^\alpha d$ is odd with $p\nmid d$, choose $t\ge1$ with
$p^t\equiv1\pmod d$, taking $t=1$ when $d=1$. Since $p^{it}\equiv1\pmod d$ for each $i$, the sum
$\sum_{i=0}^{d-1}p^{it}$ is congruent to $d\equiv0\pmod d$.
Consequently $m=p^\alpha\sum_{i=0}^{d-1}p^{it}$ is divisible by
$D=p^\alpha d$. The exponents $\alpha,\alpha+t,\ldots,
\alpha+(d-1)t$ are distinct, so the base-$p$ expansion of $m$
has exactly $d$ digits equal to $1$ and all other digits zero.
Doubling is therefore carry-free. Lucas' theorem
gives $\binom{2m}{m}\equiv2^d\pmod p$. Since $2$ is a nonsquare and
$d$ is odd, this residue is a nonsquare.
Proposition~\ref{prop:one-nonsquare} completes the proof.
\end{proof}

\begin{definition}\label{def:safe-orbit-quotient}
For $p\in\{3,5\}$, $0<x<1$, and $d\in\F_p$, define the
\emph{scale-free Lucas graph} $\mathcal Q_p(x,d)$ as follows.
For $j\ge1$ write $[j]=j/p^{\nu_p(j)}$. The vertices are the positive
integers prime to $p$. For each $j\ge1$ and $1\le k\le p-1$, let $r_k(j)$
be the least residue of $d(j+k)+\lfloor jx\rfloor$ modulo $p$. If
$r_k(j)\le p-1-k$, draw an edge $[j]\to[j+k]$ with increment $k$ and sign
$\chi_p\binom{k+r_k(j)}{k}$. Parallel edges are retained. We write $k^+$
or $k^-$ for the signed increment. The sign of a walk is the product of
its edge signs, with sign $+1$ for an empty walk. A closed walk is
\emph{odd} if it has an odd number of negative edges, equivalently if its
sign is $-1$.
\end{definition}

The next lemma connects graph vertices $[h]$ with finite mechanical-state orbits.

\begin{lemma}\label{lem:connecting-orbits}
Let $p$ be an odd prime and let $C\ge2$ be an integer with $p\nmid C$.
Put $\mathcal M=\{1,\ldots,C-1\}$. For $h\in\mathcal M$, let
$\sigma(h)\in\{0,\ldots,C-1\}$ be the unique integer satisfying
$p\sigma(h)\equiv h\pmod C$. Then
\begin{enumerate}[label=\textup{(\roman*)}]
\item $\sigma$ is a permutation of $\mathcal M$.
\item If $u,v\in\mathcal M$ and $[u]=[v]$, then
$\sigma^m(u)=v$ for some integer $m\ge0$.
\end{enumerate}
\end{lemma}

\begin{proof}
Since $p$ is invertible modulo $C$, multiplication by $p^{-1}$
permutes the nonzero residue classes modulo $C$. For $h\in\mathcal M$,
$\sigma(h)$ cannot be $0$, so $\sigma(h)\in\mathcal M$. This proves~\textup{(i)}.
If $p\mid h$, then $h/p\in\mathcal M$ and $p(h/p)=h$, whence
$\sigma(h)=h/p$. Iterating gives
$\sigma^{\nu_p(h)}(h)=[h]$ for all $h\in\mathcal M$.
If $[u]=[v]=s$, both $u$ and $v$ lie in the $\sigma$-orbit of $s$.
By~\textup{(i)}, this orbit is a finite cycle, so some nonnegative
iterate of $\sigma$ carries $u$ to $v$.
\end{proof}

For the following transition argument, let $p\in\{3,5\}$ and let
$0<D<C$ with $p\nmid C$ and $D$ even. Put $x=D/C$,
$d=-DC^{-1}\in\F_p$, and let $\sigma$ be as in
Lemma~\ref{lem:connecting-orbits}. For $1\le h<C$, write
\[
 U(h)=\lfloor hx\rfloor,\qquad
 F_h(n)=(-1)^{U(h)}\binom{Cn+h-1}{Dn+U(h)}\quad(n\ge0).
\]
For $k=0$, define $r_0(h)$ by the same residue formula as $r_k(h)$
in Definition~\ref{def:safe-orbit-quotient}.

\begin{lemma}\label{lem:normalized-digit-transition}
Let $1\le h<C$ and $0\le k<p$ satisfy
$h+k<C$ and $k+r_k(h)<p$.
Then there exists $a\in\{0,\ldots,p-1\}$ such that, for every
integer $n\ge0$,
\begin{equation}\label{eq:normalized-sign-identity}
 F_h(pn+a)\equiv\binom{k+r_k(h)}{k}F_{\sigma(h+k)}(n)\pmod p.
\end{equation}
\end{lemma}

\begin{proof}
Put $h'=\sigma(h+k)$. Since $0<x<1$, we have $0\le U(h)\le h-1$. In particular,
$0\le Dn+U(h)\le Cn+h-1$ for $n\ge0$, so $F_h(n)$ is well-defined.
As $p\nmid C$, there is a unique $a\in\{0,\ldots,p-1\}$ with
$Ca+h+k\equiv0\pmod p$. Let $r=r_k(h)$. Then
\[
 Da+U(h)\equiv-DC^{-1}(h+k)+U(h)
 \equiv d(h+k)+U(h)\equiv r\pmod p.
\]
By the hypothesis, $0\le r\le p-1-k$.

Since $1\le h+k<C$ and $0\le a<p$, the integer $Ca+h+k$ is
divisible by $p$ and satisfies $0<Ca+h+k<pC$. Hence
$(Ca+h+k)/p\in\{1,\ldots,C-1\}$ represents $p^{-1}(h+k)$ modulo
$C$. By the definition of $\sigma$,
\[
 ph'=Ca+h+k.
\]
Now $q=(Da+U(h)-r)/p$ is an integer. Using $Cx=D$ and
$hx=U(h)+\{hx\}$, we obtain
\[
 xh'-q=\frac{r+\{hx\}+kx}{p}.
\]
The conditions $0\le r\le p-1-k$, $0\le\{hx\}<1$ and $0<x<1$
give $0\le r+\{hx\}+kx<p$. Taking integer parts yields
$U(h')=q$, whence
\[
 Da+U(h)=pU(h')+r.
\]
Consequently, the upper and lower arguments of $F_h(pn+a)$ satisfy
\[
 \begin{aligned}
 C(pn+a)+h-1&=p(Cn+h'-1)+(p-1-k),\\
 D(pn+a)+U(h)&=p(Dn+U(h'))+r.
 \end{aligned}
\]
Since $0\le r\le p-1-k<p$, Lucas' theorem gives
\[
 \binom{C(pn+a)+h-1}{D(pn+a)+U(h)}
 \equiv\binom{p-1-k}{r}
 \binom{Cn+h'-1}{Dn+U(h')}\pmod p.
\]
As $r<p$, reduction of the numerator factors gives
\[
 \binom{p-1-k}{r}
 =\prod_{\ell=1}^{r}\frac{p-k-\ell}{\ell}
 \equiv(-1)^r\binom{k+r}{k}\pmod p.
\]
Since $D$ is even and $p$ is odd,
$Da+U(h)=pU(h')+r$ implies $U(h)+r\equiv U(h')\pmod2$.
Thus the factor $(-1)^r$ cancels the change of normalizing signs,
which proves \eqref{eq:normalized-sign-identity}.
\end{proof}

\begin{lemma}\label{lem:graph-realization}
Let $p\in\{3,5\}$ and let $C_0,D_0$ be integers with $p\nmid C_0$
and $0<D_0<C_0$. Put $x=D_0/C_0$ and $d=-D_0C_0^{-1}\in\F_p$.
If $\mathcal Q_p(x,d)$ has an odd closed walk $W$ through the graph
vertex $1$, then $\left(\binom{C_0n}{D_0n}\right)_{n\ge0}$
is $p$-solvable.
\end{lemma}

\begin{proof}
List the $t\ge1$ graph edges of $W$, starting at the graph vertex $1$,
in their order of occurrence as
\[
 e_s:\quad [j_s]\xrightarrow{k_s}[j_s+k_s]
 \qquad(1\le s\le t),
\]
where $(j_s,k_s)$ is a chosen realization of the $s$th edge
and $1\le k_s\le p-1$. Since $W$ is closed,
\[
 [j_1]=1,\qquad
 [j_s+k_s]=[j_{s+1}]\ (1\le s<t),\qquad
 [j_t+k_t]=1.
\]
Choose an even integer $M$ with $p\nmid M$ such that
$C=MC_0>\max_{1\le s\le t}(j_s+k_s)$, and put $D=MD_0$. Then $D$ is even, $p\nmid C$, and
$-DC^{-1}=d$ in $\F_p$. For these $C,D$, use the notation $\sigma,U,F_h$ introduced
above.

Set $q_0=1$ and $q_s=\sigma(j_s+k_s)$ for $1\le s\le t$.
Each graph edge $e_s$ gives a \emph{lifted transition}
$j_s\xrightarrow{k_s}q_s$. By
Lemma~\ref{lem:connecting-orbits}, $q_0$ and $j_1$ lie in the same
$\sigma$-orbit, as do $q_s$ and $j_{s+1}$ for $1\le s<t$, and $q_t$ and
$q_0$. Thus there are nonnegative integers $b_0,\ldots,b_t$ such that
\[
 \sigma^{b_0}(q_0)=j_1,\qquad
 \sigma^{b_s}(q_s)=j_{s+1}\ (1\le s<t),\qquad
 \sigma^{b_t}(q_t)=q_0.
\]
We may take each $b_s$ to be the least such integer.

We now \emph{list all mechanical transitions before numbering their
states}. Represent a transition by the triple (source state, increment,
target state). The lifted and connecting transitions are, respectively,
\begin{equation}\label{eq:ordered-mechanical-blocks}
 \begin{aligned}
 \mathcal L_s&=(j_s,k_s,q_s) &&(1\le s\le t),\\
 \mathcal C_s&=\bigl((\sigma^\ell(q_s),0,\sigma^{\ell+1}(q_s))\bigr)_{0\le\ell<b_s}
 &&(0\le s\le t).
 \end{aligned}
\end{equation}
Each $\mathcal C_s$ consists of $b_s$ successive \emph{connecting
transitions} $h\to \sigma(h)$, and is empty when $b_s=0$. In particular,
$\mathcal C_0$ connects $1$ to $j_1$, $\mathcal C_s$ connects $q_s$ to
$j_{s+1}$ for $1\le s<t$, and $\mathcal C_t$ connects $q_t$ back to $1$.
Concatenate these transitions in the order
\[
 \mathcal C_0,\ \mathcal L_1,\ \mathcal C_1,\ \mathcal L_2,\
 \ldots,\ \mathcal C_{t-1},\ \mathcal L_t,\ \mathcal C_t.
\]
Adjacent transitions meet, and the resulting sequence begins and ends
at mechanical state $1$. It contains
$L=t+\sum_{s=0}^t b_s$ transitions. Relabel their successive triples
as $(h_i,\eta_i,h_{i+1})$ for $0\le i<L$. Here $\eta_i=0$
for a connecting transition, whereas $\eta_i=k_s$ for the lifted
transition associated with $e_s$. By construction,
\begin{equation}\label{eq:explicit-mechanical-sequence}
 h_0=h_L=1,\qquad h_{i+1}=\sigma(h_i+\eta_i)\quad(0\le i<L).
\end{equation}
All steps have $0\le \eta_i\le p-1$ and $1\le h_i+\eta_i<C$: this is clear
for connecting transitions, while it follows from our choice of $C$
for the lifted transitions. Furthermore, each connecting transition
satisfies the carry-free condition automatically, and each lifted
transition satisfies it by the defining condition for its graph edge.
For $0\le i<L$, set $r_i=r_{\eta_i}(h_i)$ and let $a_i$ be
the digit supplied by Lemma~\ref{lem:normalized-digit-transition}.
Indeed, $\eta_i+r_i<p$ holds automatically for a connecting
transition, and follows from the graph-edge condition for a lifted
transition. Put $w_i=\binom{\eta_i+r_i}{\eta_i}$. Then
\eqref{eq:normalized-sign-identity} applies with $h=h_i$
and $k=\eta_i$ for every $i$.
Set $n_L=0$ and $n_i=pn_{i+1}+a_i$ for $i=L-1,\ldots,0$.
Then $N:=n_0=\sum_{i=0}^{L-1}a_ip^i$.
Since $F_{h_L}(n_L)=F_1(0)=1$, successive applications of
\eqref{eq:normalized-sign-identity} give
\[
 \begin{aligned}
 F_1(N)=F_{h_0}(n_0)
 &\equiv w_0F_{h_1}(n_1)
 \equiv\cdots\equiv
 \left(\prod_{i=0}^{L-1}w_i\right)F_{h_L}(n_L)\\
 &=\prod_{i=0}^{L-1}w_i\pmod p,
 \end{aligned}
\]

Each connecting transition has $\eta_i=0$ and therefore contributes
$w_i=1$. Each lifted transition contributes the factor associated with
the corresponding edge of $W$. All factors are nonzero modulo $p$
because $\eta_i+r_i\le p-1$. Hence
\[
 \chi_p(F_1(N))=\prod_{i=0}^{L-1}\chi_p(w_i)
 =\operatorname{sgn}(W)=-1.
\]
Since $F_1(N)=\binom{CN}{DN}$, this is a quadratic nonresidue.
It follows that $N>0$, for otherwise $F_1(N)=F_1(0)=1$.
Finally,
$\binom{CN}{DN}=\binom{C_0(MN)}{D_0(MN)}$ is a value of the
original ray at the positive index $MN$.
Proposition~\ref{prop:one-nonsquare} completes the proof.
\end{proof}

If $\nu_p(C)>\nu_p(D)$, Proposition~\ref{prop:value-group} gives
vanishing for all $n\ge1$. Otherwise set $\alpha=\nu_p(C)$ and
$(C_0,D_0)=(C/p^\alpha,D/p^\alpha)$. By
\eqref{eq:valuation-reduction}, the two rays have the same residues
at each index, and $p\nmid C_0$. Proposition~\ref{prop:central-common}
handles $C_0=2D_0$. For the remaining pairs, we may replace $D_0$
by $C_0-D_0$ by binomial symmetry to arrange $0<D_0<C_0/2$. Put $x=D_0/C_0$ and $d=-D_0C_0^{-1}\in\F_p$.
By Lemma~\ref{lem:graph-realization} it suffices to construct an odd
closed walk in $\mathcal Q_p(x,d)$ through $1$. The local edge rules are
\begin{equation}\label{eq:local-sign-tables}
\begin{array}{c|c|c}
\multicolumn{3}{c}{p=3}\\
k&\text{admissible }r&\text{negative }r\\\hline
1&0,1&1\\
2&0&\varnothing
\end{array}
\qquad
\begin{array}{c|c|c}
\multicolumn{3}{c}{p=5}\\
k&\text{admissible }r&\text{negative }r\\\hline
1&0,1,2,3&1,2\\
2&0,1,2&1\\
3&0,1&\varnothing\\
4&0&\varnothing
\end{array}
\end{equation}

\begin{lemma}\label{lem:two-edge-odd-walk}
Let $p\in\{3,5\}$, $0<x<1/2$, and $d\in\mathbb F_p$.
If $(p,d)=(3,2),(5,1)$, or $(5,3)$, then
$\mathcal Q_p(x,d)$ has an odd closed walk through $1$.
\end{lemma}

\begin{proof}
For $(p,d)=(3,2),(5,1),(5,3)$, we have
$r_1(1)\equiv2d\pmod p$, so $r_1(1)=1,2,1$, respectively.
Moreover, since $2x<1$,
\[
r_{p-2}(2)\equiv dp+\lfloor2x\rfloor\equiv0\pmod p.
\]
By \eqref{eq:local-sign-tables}, both edges in
\[
[1]\xrightarrow{1^-}[2]\xrightarrow{(p-2)^+}[p]=1
\]
are admissible and have the indicated signs. Hence this is an odd
closed walk through $1$.
\end{proof}

\begin{lemma}\label{lem:d0-local-edges}
Let $p\in\{3,5\}$, $0<x<1$, and $y=1/x$. In $\mathcal Q_p(x,0)$, all increments $1\le k<p$ from $j<y$ give positive edges, while for $y\le j<2y$, precisely $1\le k\le p-2$ are admissible, with the unit edge negative.
\end{lemma}
\begin{proof}
Since $d=0$, we have $r_k(j)=\lfloor jx\rfloor$ for $j<2y$. Thus $r_k(j)=0$ when $j<y$, and $r_k(j)=1$ when $y\le j<2y$. By \eqref{eq:local-sign-tables}, the former case permits all $1\le k<p$ with positive signs, while the latter permits precisely $1\le k\le p-2$, with a negative unit edge.
\end{proof}

\begin{lemma}\label{lem:d0-positive-return}
Let $p\in\{3,5\}$, $0<x<1$, and let $q\le\lceil1/x\rceil$ be a power of $p$. Then, for every vertex $[s]$ of $\mathcal Q_p(x,0)$ with $1\le s\le q$ and $p\nmid s$, there exists a directed walk from $[s]$ to $1$ consisting entirely of positive unit edges.
\end{lemma}
\begin{proof}
If $s=1$, take the empty walk. Suppose $2\le s\le q$ and $p\nmid s$. Since $q$ is a power of $p$ and $q\ge2$, we have $p\mid q$. Set $m=p\lceil s/p\rceil$. As $p\nmid s$, we have $s/p<\lceil s/p\rceil$, so $s<m$. If $n=pk>s$ is any multiple of $p$, then $k>s/p$, and hence $k\ge\lceil s/p\rceil$, giving $n\ge m$. Thus $m$ is the smallest multiple of $p$ greater than $s$. Moreover, since $s\le q$ and $p\mid q$, we have $\lceil s/p\rceil\le q/p$, so $m\le q$. Since $m$ is the smallest multiple of $p$ greater than $s$, we have $p\nmid j$ for every $s\le j<m$. Moreover, $j\le m-1\le q-1<1/x$, so by Lemma~\ref{lem:d0-local-edges}, every unit increment from $[j]$ to $[j+1]$ is admissible and positive. Consequently, successive unit increments yield the directed walk
\[
[s]\xrightarrow{1^+}[s+1]\xrightarrow{1^+}\cdots\xrightarrow{1^+}[m].
\]
Moreover, since $p\ge3$ and $s\ge2$, we have $s/p\le s/2\le s-1$. As $s-1$ is an integer, $\lceil s/p\rceil\le s-1$. Consequently, $1\le[m]\le m/p=\lceil s/p\rceil\le s-1<s=[s]$. Repeating this construction with $s$ replaced by $[m]$ whenever $s>1$ yields a strictly decreasing sequence of positive integer vertex values, which must eventually reach $1$. Concatenating the resulting positive walks completes the proof.
\end{proof}

\begin{lemma}\label{lem:d0-first-band-common}
If $p=3$ and $0<x<2/5$, or if $p=5$ and $0<x<1/2$, then $\mathcal Q_p(x,0)$ has an odd closed walk through $1$.
\end{lemma}

\begin{proof}
Let $y=1/x>2$ and $t=\lceil y\rceil$. Since $t-1<y\le t$ and $t+1<y+2<2y$, we have
\[
t-1<y\le t<t+1<2y.
\]
For every $1\le j\le t-2$, we have $j<y$, so Lemma~\ref{lem:d0-local-edges} gives a positive directed walk
\[
1=[1]\xrightarrow{1^+}[2]\xrightarrow{1^+}\cdots\xrightarrow{1^+}[t-1].
\]
Moreover, since $t-1<y\le t<2y$, the same lemma gives two directed walks
\[
[t-1]\xrightarrow{2^+}[t+1],\qquad [t-1]\xrightarrow{1^+}[t]\xrightarrow{1^-}[t+1]
\]
with signs $+1$ and $-1$, respectively.

Let $w$ be the smallest multiple of $p$ satisfying $w\ge t+1$, and set $g=w-(t+1)$. Since exactly one of the $p$ consecutive integers $t+1,\ldots,t+p$ is divisible by $p$, we have $t+1\le w\le t+p$, and hence $0\le g\le p-1$. If $g=0$, then $[t+1]=[w]$. If $1\le g\le p-2$, Lemma~\ref{lem:d0-local-edges} gives the admissible edge $[t+1]\xrightarrow{g}[w]$. If $g=p-1$, then $p\mid t$. If $p=t=3$, we have $t+2=5<2y$ since $y>5/2$. Otherwise $t\ge5$, so $t+2\le2(t-1)<2y$. Thus $y\le t+1<t+2<2y$, and Lemma~\ref{lem:d0-local-edges} gives the directed walk $[t+1]\xrightarrow{1}[t+2]\xrightarrow{p-2}[w]$. Thus, in all cases, we obtain a directed walk $B$ from $[t+1]$ to $[w]$.

Let $q$ be the greatest power of $p$ at most $t$. Since $t<pq$ and $pq$ is a multiple of $p$ exceeding $t$, the choice of $w$ gives $w\le pq$. Since $p\mid w$, we have $[w]\le w/p\le q$. Hence Lemma~\ref{lem:d0-positive-return} gives a directed walk $P$ from $[w]$ to $1$, consisting entirely of positive unit edges. Then we obtain two closed walks through $1$:
\[
\begin{aligned}
W_1:\quad &1\xrightarrow{1^+}[2]\xrightarrow{1^+}\cdots
\xrightarrow{1^+}[t-1]\xrightarrow{2^+}[t+1]
\overset{B}{\leadsto}[w]\overset{P}{\leadsto}1,\\
W_2:\quad &1\xrightarrow{1^+}[2]\xrightarrow{1^+}\cdots
\xrightarrow{1^+}[t-1]\xrightarrow{1^+}[t]
\xrightarrow{1^-}[t+1]\overset{B}{\leadsto}[w]
\overset{P}{\leadsto}1.
\end{aligned}
\]
Since $\operatorname{sgn}(W_1)=-\operatorname{sgn}(W_2)$, exactly one of them is odd.

\end{proof}

For $0<x<1/2$, put $T=(1/2-x)^{-1}>2$ and $\Delta(x,j)=\lfloor j/2\rfloor-\lfloor jx\rfloor$. Since $jx=j/2-j/T$, the identity $\lfloor m-z\rfloor=m-\lceil z\rceil$ for integral $m$ gives
\[
\Delta(x,j)=
\begin{cases}
\lceil j/T-1/2\rceil,&j\text{ odd},\\
\lceil j/T\rceil,&j\text{ even}.
\end{cases}
\]

\begin{lemma}\label{lem:reciprocal-floor-bands}
For odd $j$, we have $\Delta(x,j)=0$ if and only if $T\ge2j$, and $\Delta(x,j)=1$ if and only if $2j/3\le T<2j$. For even $j$, we have $\Delta(x,j)=1$ if and only if $T\ge j$.
\end{lemma}
\begin{proof}
For odd $j$, the formula $\Delta(x,j)=\lceil j/T-1/2\rceil$ gives $\Delta(x,j)=0$ precisely when $0<j/T\le1/2$, and $\Delta(x,j)=1$ precisely when $1/2<j/T\le3/2$. For even $j$, the formula $\Delta(x,j)=\lceil j/T\rceil$ gives $\Delta(x,j)=1$ precisely when $0<j/T\le1$. These conditions are equivalent to the stated bounds.
\end{proof}

\begin{lemma}\label{lem:common-defect-dictionary}
Let $p\in\{3,5\}$, $0<x<1/2$, and $d=(p-1)/2$. Then, for every $j\ge1$ and $1\le k<p$, we have
\begin{equation}\label{eq:common-defect-dictionary}
r_k(j)\equiv
\begin{cases}
d(k+1)-\Delta(x,j),&j\text{ odd},\\
dk-\Delta(x,j),&j\text{ even}
\end{cases}
\pmod p.
\end{equation}
\end{lemma}
\begin{proof}
Write $j=2m+\varepsilon$, where $\varepsilon\in\{0,1\}$. Since $2d+1=p$ and $\lfloor jx\rfloor=\lfloor j/2\rfloor-\Delta(x,j)$, we obtain
\begin{align*}
r_k(j)
&\equiv d(j+k)+\lfloor jx\rfloor=2md+\varepsilon d+dk+\lfloor j/2\rfloor-\Delta(x,j)\\
&=2md+\varepsilon d+dk+\lfloor m+\varepsilon/2\rfloor-\Delta(x,j)\\
&=2md+\varepsilon d+dk+m-\Delta(x,j)=m(2d+1)+d(k+\varepsilon)-\Delta(x,j)\\
&\equiv d(k+\varepsilon)-\Delta(x,j)\pmod p.
\end{align*}
The result follows by taking $\varepsilon=1$ and $\varepsilon=0$, respectively.
\end{proof}

\section{Proof of Theorem~\ref{thm:main} for \texorpdfstring{$p=3$}{p=3}}
\label{sec:p3}

Under the common reduction, let $0<x<1/2$. The case $d=2$ follows from Lemma~\ref{lem:two-edge-odd-walk}. We treat $d=0,1$ in the next two lemmas.

\begin{lemma}\label{lem:p3-d0-odd-walk}
For $0<x<1/2$, the graph $\mathcal Q_3(x,0)$ contains an odd closed walk through $1$.
\end{lemma}
\begin{proof}
For $x<2/5$, the result follows from Lemma~\ref{lem:d0-first-band-common}. Suppose $2/5\le x<1/2$ and put $T=(1/2-x)^{-1}\ge10$. Since $\lfloor x\rfloor=\lfloor2x\rfloor=0$ and $\lfloor3x\rfloor=1$, the local rules \eqref{eq:local-sign-tables} give two directed walks from $1$ to $[4]$:
\[
1=[3]\xrightarrow{1^-}[4],\qquad 1=[1]\xrightarrow{1^+}[2]\xrightarrow{2^+}[4].
\]
Their signs are $-1$ and $+1$, respectively.

For $i\ge0$, put $z_i=3^{i+1}$, $a_i=2z_i-3$ and $U_i=2(a_i+2)$. Then $a_{i+1}=3(a_i+2)$ and $U_0=10$. The $U_i$ increase without bound, so there is a unique $r\ge1$ with $U_{r-1}\le T<U_r$. Since $\lfloor4x\rfloor=1$, \eqref{eq:local-sign-tables} gives the edge
\[
[4]\xrightarrow{1^-}[5]=[15]=[a_1].
\]
If $r=1$, the preceding edge already reaches $[a_r]$. If $r>1$, then for every $1\le i<r$, the monotonicity of $U_i$ gives $T\ge U_{r-1}\ge U_i=2(a_i+2)>2(a_i+1)$. Hence both $a_i/T$ and $(a_i+1)/T$ belong to $(0,1/2)$. Now $a_ix=z_i-3/2-a_i/T$ and $(a_i+1)x=z_i-1-(a_i+1)/T$. Since $0<a_i/T,(a_i+1)/T<1/2$, we have $z_i-2<a_ix<z_i-3/2$ and $z_i-3/2<(a_i+1)x<z_i-1$. Hence $\lfloor a_ix\rfloor=\lfloor(a_i+1)x\rfloor=z_i-2\equiv1\pmod3$, since $z_i=3^{i+1}$. Since $a_{i+1}=3(a_i+2)$ and $3\nmid(a_i+2)$, we have $[a_i+2]=[a_{i+1}]$, and hence \eqref{eq:local-sign-tables} gives the directed walk
\[
[a_i]\xrightarrow{1^-}[a_i+1]\xrightarrow{1^-}[a_i+2]=[a_{i+1}]
\qquad(1\le i<r).
\]
Thus, for every $r\ge1$, concatenating the initial edge with the intermediate walks when $r>1$ gives a directed walk $P$ from $[4]$ to $[a_r]$.

Write $a=a_r$ and $z=3^{r+1}$. The relation $a_r=3(a_{r-1}+2)$ yields $U_{r-1}=2a_r/3$. Hence $2a/3=U_{r-1}\le T<U_r=2(a+2)$, and therefore
\[
ax=z-\frac32-\frac aT\ge z-3,\qquad
(a+2)x=z-\frac12-\frac{a+2}{T}<z-1.
\]
Since $x>0$, the preceding bounds give $z-3\le ax<(a+1)x<(a+2)x<z-1$. Hence $\lfloor jx\rfloor\in\{z-3,z-2\}$ for $j=a,a+1,a+2$. Since $3\mid z$, these floors are congruent to $0$ or $1$ modulo $3$. Thus \eqref{eq:local-sign-tables} gives a directed walk $Q$ from $[a_r]$ to $1$:
\[
[a_r]\xrightarrow{1}[a_r+1]\xrightarrow{1}[a_r+2]
\xrightarrow{1}[a_r+3]=[2]\xrightarrow{1^+}[3]=1.
\]

Concatenating $P$ and $Q$ gives a directed return walk from $[4]$ to $1$. Thus we obtain two closed walks through $1$:
\[
\begin{aligned}
W_1:\quad &1=[3]\xrightarrow{1^-}[4]
\overset{P}{\leadsto}[a_r]\overset{Q}{\leadsto}1,\\
W_2:\quad &1=[1]\xrightarrow{1^+}[2]\xrightarrow{2^+}[4]
\overset{P}{\leadsto}[a_r]\overset{Q}{\leadsto}1.
\end{aligned}
\]
Since $\operatorname{sgn}(W_1)=-\operatorname{sgn}(W_2)$, exactly one of them is odd.
\end{proof}

\begin{lemma}\label{lem:p3-d1-positive-return}
Let $0<x<1/2$, $T=(1/2-x)^{-1}$, and let $q\ge3$ be an odd integer satisfying $2(q-2)\le T$. Then, for every integer $1\le s<q$, there exists a directed walk from $[s]$ to $[q]$ in $\mathcal Q_3(x,1)$ consisting entirely of positive edges.
\end{lemma}

\begin{proof}
Put $v=[s]$. Since $1\le v\le s<q$ and $3\nmid v$, we have $v\le q-1\le2(q-2)\le T$. If $v$ is even, Lemma~\ref{lem:reciprocal-floor-bands} gives $\Delta(x,v)=1$. By Lemma~\ref{lem:common-defect-dictionary}, we have $r_1(v)\equiv1-\Delta(x,v)\equiv0\pmod3$. Hence \eqref{eq:local-sign-tables} gives the positive unit edge
\[
[v]\xrightarrow{1^+}[v+1].
\]

Let
\[
u=\begin{cases}
v,&v\text{ odd},\\
v+1,&v\text{ even}.
\end{cases}
\]
Then $u$ is odd and $u\le q$. If $u=q$, then $v=q-1$. The preceding positive unit edge
\[
[s]=[v]\xrightarrow{1^+}[v+1]=[q]
\]
already gives the required directed walk. Suppose $u<q$. For every odd integer $j$ with $u\le j\le q-2$, we have $2j\le2(q-2)\le T$. By Lemmas~\ref{lem:reciprocal-floor-bands} and~\ref{lem:common-defect-dictionary}, we obtain $\Delta(x,j)=0$ and $r_2(j)=0$. Hence \eqref{eq:local-sign-tables} gives a positive edge $[j]\xrightarrow{2^+}[j+2]$ for every such $j$. If $v$ is odd, then $u=v$, and successive positive $2$-edges give the directed walk
\[
[s]=[v]=[u]\xrightarrow{2^+}[u+2]\xrightarrow{2^+}\cdots\xrightarrow{2^+}[q].
\]
If $v$ is even, then $u=v+1$, and the positive unit edge followed by successive positive $2$-edges gives the directed walk
\[
[s]=[v]\xrightarrow{1^+}[v+1]=[u]\xrightarrow{2^+}[u+2]\xrightarrow{2^+}\cdots\xrightarrow{2^+}[q].
\]
\end{proof}

\begin{lemma}\label{lem:p3-d1-odd-walk}
For $0<x<1/2$, the graph $\mathcal Q_3(x,1)$ contains an odd closed walk through $1$.
\end{lemma}
\begin{proof}
Put $T=(1/2-x)^{-1}$ and $m_j=\lfloor jx\rfloor$. Since $r_k(j)\equiv j+k+m_j\pmod3$, the residues $j+m_j\equiv0,1,2\pmod3$ give, respectively, admissible edges of increment and sign $1^-,2^+,1^+$ by \eqref{eq:local-sign-tables}. Suppose $T<6$, equivalently $0<x<1/3$. For the intervals $0<x<1/4$, $1/4\le x<3/10$, and $3/10\le x<1/3$, respectively, we obtain the following closed walks:
\[
\begin{aligned}
C_1:\quad &1=[3]\xrightarrow{1^-}[4]\xrightarrow{2^+}[6]=[2]\xrightarrow{1^+}[3]=1,\\
C_2:\quad &1=[3]\xrightarrow{1^-}[4]=[12]\xrightarrow{1^-}[13]\xrightarrow{2^+}[15]=[5]\xrightarrow{1^-}[6]=[2]\xrightarrow{1^+}[3]=1,\\
C_3:\quad &1=[9]\xrightarrow{1^+}[10]\xrightarrow{2^+}[12]=[4]\xrightarrow{1^+}[5]\xrightarrow{1^-}[6]=[2]\xrightarrow{1^+}[3]=1.
\end{aligned}
\]
Hence all displayed edges are admissible, and the numbers of negative edges are $1,3,1$, respectively. Thus each $C_i$ is odd.

Suppose $T\ge6$. Let $t$ be the least odd integer exceeding $T/2$. Then $2t-4\le T<2t$ and $t\ge5$. For every odd source $j\in\{1,3,\ldots,t-2\}$, we have $2j\le2(t-2)\le T$. By Lemma~\ref{lem:reciprocal-floor-bands}, we obtain $\Delta(x,j)=0$. By Lemma~\ref{lem:common-defect-dictionary}, we have $r_2(j)\equiv3-\Delta(x,j)\equiv0\pmod3$. Hence \eqref{eq:local-sign-tables} gives the positive directed walk
\[
E:\quad 1=[1]\xrightarrow{2^+}[3]\xrightarrow{2^+}\cdots\xrightarrow{2^+}[t].
\]

Choose $\lambda=1,2,6$ according as $t\equiv2,1,0\pmod3$, so that $3\mid t+\lambda$. For every odd $j$ with $t\le j<t+\lambda$, we have $j\le t+4$ and hence $2j/3\le2(t+4)/3\le2t-4\le T<2t\le2j$. For even $j$ in this range, there is no such $j$ if $\lambda=1$. If $\lambda=2$, then $j=t+1\le2t-4\le T$. If $\lambda=6$, then $t\ge9$ and $j\le t+5\le2t-4\le T$. Therefore, Lemma~\ref{lem:reciprocal-floor-bands} gives $\Delta(x,j)=1$ for every $t\le j<t+\lambda$. For every integer $0\le i\le\lambda-1$, we have $\Delta(x,t+i)=1$. Since $t$ is odd, Lemma~\ref{lem:common-defect-dictionary} gives $r_1(t+i)=1$ when $i$ is even and $r_1(t+i)=0$ when $i$ is odd. Hence, by \eqref{eq:local-sign-tables}, the unit edge $[t+i]\to[t+i+1]$ is admissible, with sign $-1$ for even $i$ and $+1$ for odd $i$. Hence successive unit increments give a directed walk $N$ from $[t]$ to $[t+\lambda]$:
\[
N:\quad [t]\xrightarrow{1^-}[t+1]\xrightarrow{1^+}[t+2]\xrightarrow{1^-}\cdots\xrightarrow{1^{\sigma_{\lambda-1}}}[t+\lambda],
\qquad
\sigma_i=\begin{cases}-,&i\text{ even},\\+,&i\text{ odd}.\end{cases}
\]
The number of negative edges is $\lceil\lambda/2\rceil$. Since $\lambda\in\{1,2,6\}$, we have $\lceil\lambda/2\rceil\in\{1,3\}$, which is odd. Thus $\operatorname{sgn}(N)=(-1)^{\lceil\lambda/2\rceil}=-1$.

Let $q$ be the greatest power of $3$ not exceeding $t$. Since $t<3q$ and both $t$ and $3q$ are odd, if $t=3q-2$ or $t=3q-4$, then $\lambda=2$ or $1$, respectively. Otherwise $t\le3q-6$ and $\lambda\le6$. Thus $t+\lambda\le3q$. Put $s=[t+\lambda]$. Since $3\mid t+\lambda$, we have $1\le s\le(t+\lambda)/3\le q$. As $3\nmid s$ and $3\mid q$, it follows that $s<q$. Moreover, $q\le t$ and $2(t-2)\le T$ give $2(q-2)\le T$. Since $q\ge3$ is an odd integer, Lemma~\ref{lem:p3-d1-positive-return} gives a positive directed walk $R$ from $[t+\lambda]=[s]$ to $[q]=1$.

Concatenating $E$, $N$, and $R$, we obtain the closed walk
\[
W:\quad 1\overset{E}{\leadsto}[t]\overset{N}{\leadsto}[t+\lambda]\overset{R}{\leadsto}1.
\]
We have $\operatorname{sgn}(W)
=\operatorname{sgn}(E)\operatorname{sgn}(N)\operatorname{sgn}(R)
=1\cdot(-1)\cdot1=-1$. Thus $W$ is an odd closed walk through $1$.
\end{proof}

Lemmas~\ref{lem:two-edge-odd-walk}, \ref{lem:p3-d0-odd-walk}, and~\ref{lem:p3-d1-odd-walk} cover all $d\in\F_3$. Hence Lemma~\ref{lem:graph-realization} completes the proof for $p=3$.

\section{Proof of Theorem~\ref{thm:main} for \texorpdfstring{$p=5$}{p=5}}\label{sec:p5}

Under the common reduction, Lemma~\ref{lem:two-edge-odd-walk} settles $d=1,3$, while Lemma~\ref{lem:d0-first-band-common} settles $d=0$. For $d=4$, the local rules \eqref{eq:local-sign-tables} give two walks from $[1]$ to $[3]$ with opposite signs,
\[
 [1]\xrightarrow{1^+}[2]\xrightarrow{1^-}[3],
 \qquad [1]\xrightarrow{2^+}[3].
\]
The residues in these walks are $r_1(1)=3$, $r_1(2)=2$ and
$r_2(1)=2$, since $\lfloor x\rfloor=\lfloor2x\rfloor=0$.
Also $r_2(3)=\lfloor3x\rfloor\in\{0,1\}$, so $[3]\xrightarrow{2}[5]=1$ is an admissible return edge. Appending this edge to both walks gives two closed walks through $1$ with opposite signs. Hence exactly one of them is odd.

It remains to treat $d=2$. Write $\Delta_j=\Delta(x,j)$ and $T=(1/2-x)^{-1}$. We use only the following edges obtained from Lemma~\ref{lem:common-defect-dictionary} and \eqref{eq:local-sign-tables}:
\[
\begin{array}{c|c|c}
 j & \Delta_j & \text{edges used below}\\\hline
 \text{odd} & 0 & 2^-\\
 \text{odd} & 1 & 1^+,2^+\\
 \text{even} & 1 & 1^-
\end{array}
\]
For $x<1/3$ we have $r_2(1)=1$ and $r_2(3)=0$, since
$\lfloor x\rfloor=\lfloor3x\rfloor=0$. Thus
$[1]\xrightarrow{2^-}[3]\xrightarrow{2^+}[5]=1$ is an odd closed walk.

Suppose $x\ge1/3$, so $T\ge6$. Let $t$ be the least odd integer with $2t>T$. Then $t\ge5$ and $2t-4\le T<2t$. Each odd source below $t$ has defect $0$ by Lemma~\ref{lem:reciprocal-floor-bands}, so increments of $2$ give a walk from $[1]$ to $[t]$. The odd source $t$ and the even source $t+1$ both have defect $1$:
indeed, $2t/3\le2t-4\le T<2t$ and
$t+1\le2t-4\le T$ hold for $t\ge5$. The local table then gives
two walks from $[t]$ to $[t+2]$ with opposite signs,
\[
 [t]\xrightarrow{2^+}[t+2],
 \qquad [t]\xrightarrow{1^+}[t+1]\xrightarrow{1^-}[t+2].
\]
It remains to find any walk from $[t+2]$ to $[1]$.

Let $w$ be the least multiple of $5$ at least $t+2$, so
$0\le w-(t+2)\le4$. When $w=t+2$ no edge is needed. Otherwise,
starting from the odd integer $t+2$, use increments of $2$ as long
as possible and, if the remaining difference is $1$, use a final
unit increment. Each source $h$ of these edges is odd and satisfies
$t+2\le h\le t+4$. Indeed, if the final unit increment is needed,
then $w$ is even and hence $w\le t+5$ because $t+6$ is odd. For each
such source,
$2h/3\le2(t+4)/3\le2t-4\le T<2h$, where the middle
inequality follows from $t\ge5$. Consequently $\Delta_h=1$,
and both increments $1,2$ are admissible by the local table.

Let $q$ be the largest power of $5$ at most $t$. The next power $5q$ is odd and exceeds $t$, so $5q\ge t+2$. Hence $w\le 5q$ and $s=[w]\le q$. If $s$ is even, then $s+1\le q$ since $q$ is odd, and
$s\le t\le2t-4\le T$ gives a defect-$1$ edge of increment $1$ from
$[s]$ to $[s+1]$. Starting at the odd integer $s$ or $s+1$, use
increments of $2$ to reach $q$. Each source $j$ is odd and satisfies
$j\le q-2\le t-2$, so $2j\le T$ and its defect is $0$. This gives the desired return to $[q]=[1]$. Using the same entrance and return for both walks from $[t]$ to $[t+2]$ yields closed walks of opposite signs. This proves the required existence of an odd closed walk for $d=2$ and completes the proof for $p=5$.

Finally, under the valuation condition, $C_0=2D_0$ is equivalent to $C=2D$. Division by the odd integer $p^{\nu_p(C)}$ preserves the parity of $D$, so Proposition~\ref{prop:central-common} excludes exactly the central pairs $(C,D)=(4m,2m)$ with $m\in\mathbb Z_{\ge1}$. The noncentral cases and the valuation obstruction now give both directions of Theorem~\ref{thm:main}.

\begin{proof}[Proof of Corollary~\ref{cor:all-primes}]
For $p>5$, apply Moshe's theorem. For $p=3,5$, apply Theorem~\ref{thm:main}. For $p=2$, the valuation condition is equivalent to $G_2(C,D)\ne\varnothing$ by Proposition~\ref{prop:value-group}. When it holds, $G_2(C,D)=\{1\}$ and both residues occur infinitely
often. When it fails, no positive index gives $1$, and $n=0$ gives
it only once.
\end{proof}

\section{Shifted vanishing}\label{sec:shifted}

\begin{proposition}\label{shift:prop:action}
Let $a>b>0$ be integers, let $c,d\in\mathbb Z$, and let $p$ be a prime
with $p\nmid a$. Put $G=G_p(a,b)$ and $\mathcal S=\mathcal A_p(a,b;c,d)$.
Then $G$ is a nonempty subgroup of $\F_p^\times$. Each product $xy$ with
$x\in G\cup\{0\}$ and $y\in\mathcal S$ occurs at arbitrarily large
proper indices. In particular,
\begin{enumerate}[label=\textup{(\roman*)}]
 \item every residue in $\mathcal S$ occurs infinitely often,
 \item if $G=\F_p^\times$ and $\mathcal S$ contains a nonzero residue, then
 every nonzero residue occurs infinitely often,
 \item the shifted family vanishes modulo $p$ at every proper index if and
 only if it vanishes modulo $p$ for all sufficiently large indices, and
 \item the residue $0$ occurs infinitely often at proper indices.
\end{enumerate}
\end{proposition}

\begin{proof}
Since $p\nmid a$, Proposition~\ref{prop:value-group} gives the subgroup
assertion and ensures that every $x\in G\cup\{0\}$ is represented by
$\binom{au}{bu}$ at some $u\ge1$. Choose $v\in\mathcal I(a,b;c,d)$
representing $y$. For every sufficiently large integer $s$ we have
$0\le bv+d\le av+c<p^s$. Set $N_s=up^s+v$. Then
$0\le bu p^s+bv+d\le au p^s+av+c$, so $N_s$ is proper, and the two
low blocks are $bv+d$ and $av+c$. By \eqref{eq:block-lucas},
\[
 \binom{aN_s+c}{bN_s+d}\equiv
 \binom{au}{bu}\binom{av+c}{bv+d}\equiv xy\pmod p.
\]
As $u\ge1$, the indices $N_s$ tend to infinity with $s$. Take $x=1$
for \textup{(i)} and $x=ry^{-1}$ for \textup{(ii)} when $y\ne0$ and
$r\in\F_p^\times$. Part~\textup{(iii)} follows from \textup{(i)} and
the fact that all sufficiently large indices are proper. For
\textup{(iv)}, take $x=0$ and any $y\in\mathcal S$, which is nonempty
because the proper-index set is cofinite.
\end{proof}

\begin{corollary}\label{shift:cor:p35-full-action}
Let $p\in\{3,5\}$ and let $a>b>0$ be integers with $p\nmid a$. Suppose
$(a,b)\notin\{(4m,2m):m\in\mathbb Z_{\ge1}\}$. If a shifted family
$\binom{an+c}{bn+d}$ with $c,d\in\mathbb Z$ has a nonzero value modulo
$p$ at one proper index, then every nonzero residue modulo $p$ occurs at
arbitrarily large proper indices.
\end{corollary}

\begin{proof}
Theorem~\ref{thm:main} gives $G_p(a,b)=\F_p^\times$, so
Proposition~\ref{shift:prop:action}\textup{(ii)} applies.
\end{proof}

\begin{proof}[Proof of Theorem~\ref{thm:sufficient}]
For $n\ge1$, the identities
$\binom{N-1}{K}=\frac{N-K}{N}\binom NK$ and
$\binom{N-1}{K-1}=\frac K N\binom NK$, with $N=an$ and
$K=bn$, give the exact integer equalities
\[
 a\binom{an-1}{bn}=(a-b)\binom{an}{bn},
 \qquad
 a\binom{an-1}{bn-1}=b\binom{an}{bn}.
\]
Since $p\nmid a$, reduction modulo $p$ proves both assertions.
\end{proof}

\begin{proposition}\label{shift:prop:upper-rigidity}
Let $a>b>0$ be integers, let $p$ be a prime with $p\nmid a$, and let
$\delta\in\mathbb Z$. Then $\binom{an-1}{bn+\delta}\equiv0\pmod p$ for all
sufficiently large $n$ if and only if either $\delta=0$ and $p\mid a-b$,
or $\delta=-1$ and $p\mid b$.
\end{proposition}

\begin{proof}
Theorem~\ref{thm:sufficient} gives sufficiency. For necessity, suppose
first that $\delta\ge0$. Fix $j\ge0$ and choose $L$ to be a sufficiently
large positive multiple of the order of $p$ modulo $a$. Then
$m=(p^L-1)/a$ and $n=p^j m$ are positive integers. As $L$ increases, so
does $n$. Since $0<b<a$, for large $L$ we have
$0\le bn+\delta\le an-1$, and the assumed vanishing applies. The upper argument has the exact base-$p$ expansion
\[
 an-1=p^{L+j}-1-p^j
 =(p-2)p^j+\sum_{\substack{0\le i<L+j\\i\ne j}}(p-1)p^i.
\]
Thus its digit at position $j$ is $p-2$ and every other digit
below position $L+j$ is $p-1$, with positions counted from zero. For fixed $j$, both arguments are less than $p^{L+j}$ when $L$ is
sufficiently large, since $b<a$ and $\delta$ is fixed. Every other
upper digit is $p-1$, so the only possible violation of the digitwise
Lucas inequalities occurs at position $j$. The assumed vanishing
therefore forces the lower digit at this position to equal $p-1$.
Because $n=p^jm$,
\[
 \left\lfloor\frac{bn+\delta}{p^j}\right\rfloor
 =bm+\left\lfloor\frac{\delta}{p^j}\right\rfloor.
\]
The digit in position $j$ is the least residue modulo $p$ of this
integer. It must therefore satisfy
$bm+\lfloor\delta/p^j\rfloor\equiv-1\pmod p$.
Multiplication by $a$ gives
$abm+a\lfloor\delta/p^j\rfloor\equiv-a\pmod p$.
Since $abm=b(p^L-1)\equiv-b\pmod p$, we obtain
\[
 a-b+a\left\lfloor\frac{\delta}{p^j}\right\rfloor\equiv0\pmod p.
\]
Taking $p^j>\delta$ yields $p\mid a-b$. If $\delta>0$, take $j$ with
$p^j\le\delta<p^{j+1}$. Then $\lfloor\delta/p^j\rfloor$ is in
$\{1,\ldots,p-1\}$, contradicting the congruence because $p\nmid a$.
Hence $\delta=0$. If $\delta\le-1$, then at all sufficiently large $n$
binomial symmetry gives
$\binom{an-1}{bn+\delta}=\binom{an-1}{(a-b)n+(-1-\delta)}$.
The nonnegative-offset case applied with lower slope $a-b$ gives
$-1-\delta=0$ and $p\mid a-(a-b)=b$.
\end{proof}

\begin{proof}[Proof of Theorem~\ref{thm:main-classification}]
Proposition~\ref{shift:prop:action}\textup{(iii)} gives
\textup{(a)}$\Leftrightarrow$\textup{(b)}. Assume \textup{(a)}.
If $a\nmid c+1$, then $c+1$ is a unit modulo the prime $a$.
Because $p$ is a primitive root modulo $a$, there exists
$L_0\in\{0,\ldots,a-2\}$ with $p^{L_0}\equiv c+1\pmod a$.
All exponents $L=L_0+k(a-1)$ satisfy the same congruence,
so they can be chosen arbitrarily large.
For $n=(p^L-c-1)/a$ the upper argument is $p^L-1$. These indices tend to
infinity, so $bn+d$ and $(a-b)n+c-d$ are both nonnegative for large $L$.
The index is then proper. Each of the first $L$ upper digits is $p-1$,
and the lower argument is less than $p^L$, so Lucas' theorem gives a
nonzero value, a contradiction. This use of an upper argument with
all digits $p-1$ also appears in \cite[Theorem~2.2]{GuoKrattenthaler2014}.

Thus $t=(c+1)/a$ is an integer. Setting $m=n+t$ and $\delta=d-bt$
gives $\binom{an+c}{bn+d}=\binom{am-1}{bm+\delta}$. Since $m=n+t$
ranges over all sufficiently large integers as $n$ does,
Proposition~\ref{shift:prop:upper-rigidity} gives $\delta=0$ and
$p\mid a-b$, or $\delta=-1$ and $p\mid b$. The equalities
$a\delta=ad-b(c+1)$ and $a(\delta+1)=a(d+1)-b(c+1)$ identify these
with the alternatives in \textup{(c)}. The two divisibility conditions
cannot both hold: otherwise $p\mid b$ and $p\mid a-b$ would imply
$p\mid a$, contrary to the hypothesis.

Conversely, either equality in \textup{(c)} implies $a\mid b(c+1)$.
Since $a$ is prime and $0<b<a$, it follows that $a\mid c+1$. At every
proper index $a(n+t)-1=an+c\ge0$, so the integer $m=n+t$ is at least
$1$. The first branch has $\delta=0$ and $p\mid a-b$. The second has
$\delta=-1$ and $p\mid b$. Theorem~\ref{thm:sufficient} in each case
gives divisibility at that index, proving \textup{(b)}.
\end{proof}

\begin{corollary}\label{shift:cor:distribution-dichotomy}
Assume \eqref{eq:standing}, and let $c,d\in\mathbb Z$. If one of the two
alternatives in Theorem~\ref{thm:main-classification}\textup{(c)} holds,
then the shifted family vanishes modulo $p$ at every proper index.
For all other shifts, every residue modulo $p$ occurs at infinitely many
proper indices.
\end{corollary}

\begin{proof}
Theorem~\ref{thm:main-classification} proves the vanishing assertion
and gives a nonzero value at a proper index for all other shifts.
Since $a$ is prime and $p\nmid a$, we have $\nu_p(a)=0\le\nu_p(b)$ and
$a$ cannot equal $4m$ for a positive integer $m$. Thus
Corollary~\ref{cor:all-primes} implies $G_p(a,b)=\F_p^\times$. For the
remaining shifts, Proposition~\ref{shift:prop:action}\textup{(ii)}
gives infinitely many occurrences of each nonzero residue and
\textup{(iv)} gives infinitely many occurrences of $0$.
\end{proof}

\section{Concluding remarks and open problems}\label{sec:conclusion}
Theorem~\ref{thm:main} completes Moshe's $p$-solvability classification
at the exceptional primes $3$ and $5$, and Corollary~\ref{cor:all-primes}
gives the resulting classification for all primes.  For shifted families,
Proposition~\ref{shift:prop:action} provides the bridge between the two
parts of the paper: the unshifted nonzero group acts on shifted values, and
any shifted residue attained at one proper index recurs arbitrarily far out.
Under the primitive-root hypothesis, Theorem~\ref{thm:main-classification}
and Corollary~\ref{shift:cor:distribution-dichotomy} distinguish eventual
vanishing from infinite occurrence of every residue. We record examples
and a finite test that applies also outside the primitive-root setting.

\begin{corollary}
\label{shift:cor:all-n}
Assume \eqref{eq:standing} and let $c,d\ge0$.  Then
\(p\mid\binom{an+c}{bn+d}\quad\text{for every }n\ge0\)
if and only if one of the two alternatives in
Theorem~\ref{thm:main-classification} holds.
\end{corollary}

\begin{proof}
By Theorem~\ref{thm:main-classification}, either branch gives vanishing at
every proper index.  In either branch $a\mid c+1$ and, because $c\ge0$,
$t=(c+1)/a\ge1$.  The identities
\((c,d)=(at-1,bt) \quad\text{or}\quad (c,d)=(at-1,bt-1)\)
show that every $n\ge0$ is proper. Indeed, writing $m=n+t\ge1$,
the respective upper and lower arguments are $(am-1,bm)$ and
$(am-1,bm-1)$. In the first case $(a-b)m-1\ge0$, and in the
second case $bm-1\ge0$ and $(a-b)m\ge0$. Thus all the required
inequalities hold.  Conversely, the stated divisibility for every $n\ge0$ implies
eventual vanishing, so Theorem~\ref{thm:main-classification} applies.
\end{proof}

\begin{corollary}
\label{shift:cor:HY35}
For every $n\ge0$,
\(\binom{3n+2}{n+1}\equiv0\pmod2\).
Hence the nonvanishing question in \cite[Problem~3.5]{HeYuan2024} has a
negative answer even when both shifts are nonnegative.
\end{corollary}

\begin{proof}
Put $m=n+1$.  Theorem~\ref{thm:sufficient}(i), with $(a,b,p)=(3,1,2)$,
gives $\binom{3m-1}{m}\equiv0\pmod2$.  Alternatively, the exact identity
$3\binom{3m-1}{m}=2\binom{3m}{m}$ proves this immediately.
No primitive-root assumption is used in this counterexample.
\end{proof}

\begin{remark}\label{shift:rem:p2families}
The classification also specializes cleanly in concrete examples.
For $(a,b,p)=(5,1,2)$, the prime $2$ is a primitive root modulo $5$ and
only branch~\textup{(i)} occurs.  Thus
\(\binom{5n+c}{n+d}\equiv0\pmod2\quad(n\gg1)\)
if and only if
\((c,d)=(5t-1,t),\quad t\in\mathbb Z\).
For nonnegative shifts, $t\ge1$, and the congruence then holds for every
$n\ge0$.  In particular,
\(\binom{5n+4}{n+1}\equiv0\pmod2\quad(n\ge0)\).

The second branch appears for $(a,b,p)=(5,2,2)$, again with $2$ a
primitive root modulo $5$.  Here only branch~\textup{(ii)} occurs, and the
nonnegative eventually vanishing shifts are
\((c,d)=(5t-1,2t-1),\quad t\ge1\).
For example, we have
\(\binom{5n+4}{2n+1}\equiv0\pmod2\quad(n\ge0)\).
\end{remark}

We now turn to the situation beyond the primitive-root hypothesis.
For distinct primes $a$ and $p$, write
$H_a(p):=\langle p\rangle\le(\mathbb Z/a\mathbb Z)^\times$.

\begin{remark}\label{shift:rem:where-pr-root-used}
The primitive-root hypothesis enters only in the upper-shift reduction in the proof of
Theorem~\ref{thm:main-classification}, where it ensures that every nonzero
residue modulo $a$ is a power of $p$.  Once $a\mid c+1$ has been obtained
and the upper shift is translated to $-1$, Proposition~\ref{shift:prop:upper-rigidity}
completes the normalized necessity argument without any primitive-root
hypothesis.  The primality of $a$ is also used in that reduction to make every
nonzero residue class a unit and, in the converse direction, to guarantee
$\gcd(a,b)=1$ from $0<b<a$.
Without the primitive-root hypothesis, the upper-shift argument only excludes
upper-offset classes for which $c+1$ lies in the cyclic subgroup
$\langle p\rangle\subseteq(\mathbb Z/a\mathbb Z)^\times$.
\end{remark}

\begin{proposition}
\label{shift:prop:7-3-cycle}
For every $n\ge0$,
\begin{equation}\label{eq:7-3-nonprimitive-cycle}
 \binom{7n+2}{3n+1}\equiv
 \binom{7n+4}{3n+2}\equiv
 \binom{7n+5}{3n+2}\equiv0\pmod2.
\end{equation}
Consequently, for every $t\in\mathbb Z$, each of the three families
\[
 \binom{7n+7t+2}{3n+3t+1},\qquad
 \binom{7n+7t+4}{3n+3t+2},\qquad
 \binom{7n+7t+5}{3n+3t+2}
\]
is even for all sufficiently large $n$.
\end{proposition}

\begin{proof}
Put
\(F_0(n)=\binom{7n+2}{3n+1}\), \(F_1(n)=\binom{7n+4}{3n+2}\), \(F_2(n)=\binom{7n+5}{3n+2}\).
Lucas' theorem modulo $2$, applied to the least significant binary digit,
gives the closed decimation system
\[
\begin{array}{lll}
 F_0(2m)\equiv0, &\qquad& F_0(2m+1)\equiv F_1(m),\\
 F_1(2m)\equiv F_0(m),&& F_1(2m+1)\equiv F_2(m),\\
 F_2(2m)\equiv F_0(m),&& F_2(2m+1)\equiv0
\end{array}
\qquad(\bmod 2).
\]
Since
\(F_0(0)=\binom21=2\), \(F_1(0)=\binom42=6\), \(F_2(0)=\binom52=10\),
strong induction proves \eqref{eq:7-3-nonprimitive-cycle}.  Replacing $n$
by $n+t$ proves the translated statements once $n+t\ge0$.
\end{proof}

\begin{remark}
\label{shift:rem:no-pr-root-reduction}
Here
\(\operatorname{ord}_7(2)=3<6\), \(H_7(2)=\langle2\rangle=\{1,2,4\} \subsetneq(\mathbb Z/7\mathbb Z)^\times\).
The three base states in Proposition~\ref{shift:prop:7-3-cycle} have
\(c+1\equiv3,5,6\pmod7, \quad \{3,5,6\}=3H_7(2)\),
the complementary coset of $H_7(2)$.  Since $2\mid7-3$ but $2\nmid3$,
the primitive-root classification, if it were valid here, could only use
branch~\textup{(i)}.  Yet for the three translated families above one has
respectively
\(7d-3(c+1)=-2,-1,-4\),
so none satisfies $7d=3(c+1)$.  Thus, without the primitive-root hypothesis, additional affine branches
can occur.  The phenomenon is not confined to exceptional initial indices.
In particular, eventual vanishing need not reduce by an integer translation
to the upper shift $c=-1$.

The coset alone cannot determine vanishing. For the same
$(a,b,p,c)=(7,3,2,2)$, the shift $d=1$ gives vanishing by
Proposition~\ref{shift:prop:7-3-cycle}, whereas $d=0$ gives
$\binom20=1$ at the proper index $n=0$. By
Proposition~\ref{shift:prop:action}, this nonzero value recurs at
arbitrarily large proper indices.
\end{remark}

Fix integers $a>b>0$ and a prime $p$. For an integer offset pair
$(u,v)$ and a digit $\varepsilon\in\{0,\ldots,p-1\}$, write
\[
 a\varepsilon+u=pu'+r,\qquad b\varepsilon+v=pv'+s,
 \qquad 0\le r,s<p.
\]
Retain the directed edge from $(u,v)$ to $(u',v')$ labelled
$\varepsilon$ exactly when $s\le r$. For instance, the three states
in Proposition~\ref{shift:prop:7-3-cycle} are closed under the retained
edges. For example, from $(2,1)$ the digit $0$ yields
$7\cdot0+2=2\cdot1+0$ and $3\cdot0+1=2\cdot0+1$.
The resulting digit factor is $\binom01=0$, so this edge is discarded. Call $(u,v)$ an accepting
state if $0\le v\le u$ and $\binom uv\not\equiv0\pmod p$.

\begin{proposition}\label{shift:prop:finite-test}
Let $a>b>0$ be integers and let $p$ be a prime with $p\nmid a$. For
$c,d\in\mathbb Z$, only finitely many offset pairs are reachable from
$(c,d)$ along retained edges. The family $\binom{an+c}{bn+d}$ vanishes
modulo $p$ for all sufficiently large $n$ if and only if no accepting
state is reachable.
\end{proposition}

\begin{proof}
Write $n=pm+\varepsilon$. Its upper and lower
arguments at $(u,v)$ are $p(am+u')+r$ and $p(bm+v')+s$. If $n$ is proper at $(u,v)$, then the two original arguments
satisfy $0\le bn+v\le an+u$. Taking their integer quotients by
$p$ gives $0\le bm+v'\le am+u'$, so $m$ is proper at $(u',v')$.
Lucas' theorem therefore gives
\[
 \binom{an+u}{bn+v}\equiv
 \binom rs\binom{am+u'}{bm+v'}\pmod p.
\]
Thus a nonzero value at a proper $n$ forces a retained edge for each
digit of $n$, read from the least significant one. After the digits
are exhausted, the remaining index is $0$ and the terminal state
is accepting. Conversely, suppose a path with labels
$\varepsilon_0,\ldots,\varepsilon_{L-1}$ leads from $(c,d)$ to an
accepting state, allowing $L=0$. Starting at the terminal index
$n_L=0$, set $n_i=pn_{i+1}+\varepsilon_i$ for $i=L-1,\ldots,0$.
At a reverse step, assume
$0\le bn_{i+1}+v'\le an_{i+1}+u'$ at the terminal side.
Since the retained edge has $0\le s\le r<p$, we obtain
$0\le p(bn_{i+1}+v')+s\le p(an_{i+1}+u')+r$.
By the displayed digit decompositions, these are precisely the
lower and upper arguments at $n_i$, establishing properness
inductively. The same Lucas
identity gives nonvanishing at $n_i$ because both factors are nonzero.
This yields a nonzero value at the proper index
$n_0=\sum_{i=0}^{L-1}\varepsilon_i p^i$. For $L=0$,
this statement is exactly the acceptance condition at $(c,d)$.

The reachable pairs lie in the finite box
\[
 [\min(c,0),\max(c,a)]\times[\min(d,0),\max(d,b)].
\]
Set $L_c=\min(c,0)\le0$ and $U_c=\max(c,a)\ge a$.
If $L_c\le u\le U_c$ and $0\le\varepsilon\le p-1$, then
\[
 L_c\le\frac{L_c}{p}\le\frac{a\varepsilon+u}{p}
 \le\frac{a(p-1)+U_c}{p}\le U_c.
\]
The first inequality uses $L_c\le0$ and the last uses
$a\le U_c$. Since $L_c,U_c$ are integers, taking the floor gives
$L_c\le u'=\lfloor(a\varepsilon+u)/p\rfloor\le U_c$. The same argument applies
to $v$. The initial state is in this box, which proves the claim.
Consequently a breadth-first search, with repeated states discarded,
terminates and decides whether a nonzero proper value exists. By
Proposition~\ref{shift:prop:action}\textup{(iii)}, its absence is
equivalent to eventual vanishing.
\end{proof}

The finite test leaves open an arithmetic description of the
vanishing shifts when $p$ does not generate all nonzero classes modulo $a$.

\begin{problem}
\label{prob:nonprimitive-classification}
Let $a$ and $p$ be distinct primes and let $0<b<a$ be an integer.
When $H_a(p)$ is a proper subgroup of $(\mathbb Z/a\mathbb Z)^\times$,
give a closed necessary-and-sufficient arithmetic condition,
preferably in congruence form, on $c,d\in\mathbb Z$ for
$p\mid\binom{an+c}{bn+d}$ at all sufficiently large $n$.
In particular, characterize the families beyond the two branches in
Theorem~\ref{thm:main-classification}.
\end{problem}

One may also ask for such a description when $a$ is composite and
$p\nmid a$. In this setting a nonzero residue $c+1$ modulo $a$ may be
a nonunit.

\section*{Use of generative AI}
A generative AI tool was used in a supporting role for editing the exposition, proofreading, LATEX preparation, and consistency checks of the arguments, calculations, and references. The author takes full responsibility for the content and correctness of this work.

\end{document}